%% file: concadro_l4dc_arxiv.tex
\makeatletter
\let\savedSetCurrentFile\set@curr@file
\makeatother

\documentclass{l4dc2027}

\makeatletter
\let\set@curr@file\savedSetCurrentFile
\makeatother

\title[Cost-Aware DRO]{Cost-Aware Distributionally Robust Optimization}
\usepackage{times}
\usepackage{preamble}

\coltauthor{%
 \Name{Mathijs Schuurmans}\Email{mathijs.schuurmans@kuleuven.be}\\
 \Name{Panagiotis Patrinos} \Email{panos.patrinos@kuleuven.be}\\
 \addr KU Leuven, Dept. Electrical Engineering (ESAT) \\ Kasteelpark Arenberg 10 \\3001 Leuven, Belgium
}

\begin{document}

\maketitle
\thispagestyle{empty}

\begin{abstract}%
\input{sections/abstract}
\end{abstract}

\begin{keywords}%
  Distributionally robust optimization,
  data-driven optimization, finite-sample guarantees, stochastic control
\end{keywords}

\section{Introduction}

\input{sections/intro.tex}

\section{Preliminaries}
\input{sections/setup.tex}

\section{Cost-aware DRO}

\input{sections/cadro.tex}

\section{Tractable reformulations}
\input{sections/tractable.tex}

\section{Numerical experiments}\label{sec:numerical}

We study the practical behavior of the proposed method 
using several numerical examples. Full experimental details are 
provided in the supplementary material.

\input{sections/experiments/ex-mult-noise.tex}

\input{sections/experiments/comparison.tex}

\section{Conclusion}
\input{sections/conclusion.tex}

\subsection*{Generative AI Use}

Generative AI tools were used for spell-checking and proofreading for correctness;
aiding in developing mathematical proofs; aiding in implementation of the experiments.
None of the text in this work was authored by AI. 
The authors reviewed and verified all AI-assisted content and take responsibility for the
content of the paper.

\bibliography{references}

\end{document}

%% file: sections/abstract.tex
Distributionally robust optimization is a powerful framework to provide
out-of-sample guarantees for data-driven decision making. However,
using traditional ambiguity sets, it is overly conservative in practice.
This forces practitioners to hand-tune the ambiguity set, voiding the
statistical guarantees.
Cost-aware distributionally robust optimization (CADRO) aims to address 
this by calibrating its ambiguity sets based on the cost function rather than
the underlying (potentially high-dimensional) random variable.
In this work, we extend the original CADRO formulation beyond finitely
supported distributions and propose an improved ambiguity set based on
first-order stochastic dominance.
We provide distribution-free calibration procedures that ensure the optimized
robust objective upper-bounds the out-of-sample expected loss with prescribed
finite-sample confidence.
We show that the worst-case expectation reduces exactly to a weighted sum of
worst-case losses over nested sublevel sets of a reference loss and 
provide exact reformulations for common convex special cases.
We illustrate the approach on several numerical experiments.

%% file: sections/intro.tex
We consider the stochastic program
\begin{equation}\label{eq:stochastic-program}
  \minimize_{\theta \in \Theta \subseteq \R^n} \E\bigl[\ell(\theta,\xi)\bigr],
\end{equation}
where $\xi: \Omega \to \Xi \subseteq \R^d$ is a random variable
defined on a probability space $(\Omega, \F, \prob)$.
This problem, known as expected risk minimization \citep{vapnikNatureStatisticalLearning2010},
underlies the majority of modern machine learning, stochastic optimal control, and more.
However, it is mostly a conceptual problem, as typically,
the true probability distribution $\prob$ is unknown.
The classical practice is to replace the expected value by a sample average
over observed examples $\xi_i$, $i = 1, \dots, \nsample$,
resulting in the estimator
\begin{equation} \tag{SAA} \label{eq:saa}
  \VSAA_\nsample \dfn \inf_{\theta \in \Theta} \frac{1}{\nsample} \sum_{i=1}^\nsample \ell(\theta, \xi_i).
\end{equation}
Although for fixed $\theta$, the sample average is known to be an unbiased 
estimator of $\E[\ell(\theta, \xi)]$, the same is not true of $\VSAA_\nsample$.
Indeed, assuming $\xi_i$ to be \ac{iid} copies of $\xi$,
$\E[ \VSAA_\nsample ] \leq \inf_{\theta \in \Theta} \E[\ell(\theta, \xi)] \leq
\E[\ell(\thetaSAA, \xi)]$
for any $\nsample \in \N$, where $\thetaSAA$ is any minimizer of \eqref{eq:saa}
\citep[Prop. 8.1]{royset_OptimizationPrimer_2021}.
This \textit{downward bias} tells us that the \ac{SAA} will tend to underestimate
its out-of-sample losses, which lies at the core of well-known issues such as \textit{overfitting}.

There are many applications where a statistically valid certificate of performance 
is required (or at least desirable), before deploying a data-driven solution. 
\Ac{DRO} aims to address this by solving
\( 
 \VDRO \dfn \inf_{\theta \in \Theta} \sup_{P \in \amb} \E_P[ \ell(\theta, \xi) ],
\)
where $\amb$ is some set of probability distributions, known as an \textit{ambiguity set},
and $\E_P$ denotes the expectation under a distribution $P$.
Typically, the ambiguity set $\amb$ is calibrated based on data to ensure
$\prob \in \amb$ with some specified probability.
(Note that the probability is over $\amb$, since it depends on the random sample.)
Evidently, this implies that if $\thetaDRO$ is a solution of \eqref{eq:dro}, then
$\VDRO \geq \E[\ell(\thetaDRO, \xi)]$ with that 
same probability.

However, this leaves a lot of freedom in the selection of $\amb$.
Indeed, many different classes of ambiguity sets have been proposed in the literature:
moment-based \citep{delage-ye-2010} and Wasserstein ambiguity sets \citep{mohajerin-esfahani-kuhn-2018}
being some of the most prominent choices.
See \cite{kuhn_DistributionallyRobustOptimization_2025,rahimian-mehrotra-2022}
for a comprehensive survey.
Despite its useful theoretical properties, \ac{DRO} methods are often 
observed to be overly 
conservative in practice.
Although there may be several factors contributing towards this, 
we highlight two in particular.

First, ambiguity sets parametrized and calibrated independently from the 
underlying optimization problem may protect against distributional
deviations that have little effect on the objective,
thus making inefficient use of the available data.
 
Second, estimating the distribution of a high-dimensional random vector
$\xi$ can require large samples to obtain informative ambiguity sets \citep{wainwrightHighdimensionalStatisticsNonasymptotic2019}.
For instance, theoretical bounds on the radius for Wasserstein ambiguity 
sets are typically impractical, requiring the use of bootstrapping
or cross-validation to calibrate the sets in practice
\citep{mohajerin-esfahani-kuhn-2018,HanasusantoKuhn2018,peng_DataDrivenOptimizationDistributionally_2024,long_DistributionallyRobustPolicy_2024}.

\Ac{CADRO} \citep{schuurmans_DistributionallyRobustOptimization_2023}
aims to address these issues by calibrating an ambiguity set based on the scalar
cost at some given reference solution. However, this formulation was restricted to distributions with
a finite support, and furthermore underutilized the information in the 
data by bounding only the mean of the reference cost in the ambiguity set.

Other recent approaches also incorporate the objective function into ambiguity-set design.
\citet{fang_DistributionallyRobustOptimization_2026} bound the increase
in expected loss relative to a data-driven reference distribution,
uniformly over all feasible decisions.
Although they establish finite-sample guarantees, their numerical experiments use
validation-tuned radii.
\citet{ohnemus_LossAwareDistributionallyRobust_2026} instead optimize
the transport cost defining the ambiguity set to reduce the resulting
worst-case objective, subject to a bootstrap-based coverage constraint.
The latter approach does not provide finite-sample guarantees for its
bootstrap-based coverage constraint.

\textbf{Contributions.} This work extends the work of \cite{schuurmans_DistributionallyRobustOptimization_2023}
to cover general (non-discrete) distributions.
Furthermore, we propose a more refined ambiguity set construction
based on stochastic dominance, yielding
\iac{DRO} formulation whose worst-case cost is guaranteed to be no more conservative than the
corresponding mean-constrained formulation.

\textbf{Notation.}
Given a vector $v \in \R^n$, let $\srt{v} \in \R^n$ denote the unique 
vector whose elements are those of $v$ sorted in increasing order, i.e.,
$\srt{v}_1 \leq \srt{v}_2 \leq \dots \leq \srt{v}_n$. 
For $n \in \N \setminus \{0\}$, we define $[n] = \{1, \dots, n\}$.
We denote the probability simplex in $\R^n$ by
$\simplex_n \dfn \{ w \in \R^n \mid w \geq 0, \sum_{i=1}^n w_i = 1 \}$, 
where inequality is understood element-wise.
For any set $A \subseteq \R^n$, we define $\1_{A}(x) = 1$ if $x \in A$
and $0$ otherwise. We write $X \eqd Y$ when random variables $X$ and $Y$ 
are equal in distribution.
We define the positive part of $x \in \R$ as $[x]_+ \dfn \max \{x, 0\}$.

%% file: sections/setup.tex
We consider the stochastic program \eqref{eq:stochastic-program}
and write its population objective and optimal value as
\begin{equation*}
  V(\theta) \dfn \E[\ell(\theta,\xi)],
  \qquad
  V^\star \dfn \inf_{\theta\in\Theta} V(\theta).
\end{equation*}
We assume that $\theta \mapsto \ell(\theta,\xi)$ is lower semicontinuous for all
$\xi \in \Xi$, and that $\xi \mapsto \ell(\theta, \xi)$ is integrable for all 
$\theta \in \Theta$.
We assume access to
\iac{iid} sample $\Xi_\nsample = (\xi_1, \dots, \xi_\nsample )$ of
the random variable $\xi: \Omega \to \Xi \subseteq \R^d$,
with true-but-unknown distribution\footnote{
The distribution (or \textit{law}) of $\xi$ is defined as 
$\Ps(A) \dfn \prob \{ \xi \in A\}$ for all $A \in \borel(\Xi)$, with $\borel(\Xi)$ 
the Borel $\sigma$-algebra on $\Xi$.
} $\Ps$.
Our goal is to construct an estimator $\theta_\nsample: \Xi^\nsample \to \Theta$
and a corresponding cost estimate $\hat{V}_\nsample: \Xi^\nsample \to \R$,
satisfying the following finite-sample guarantee
  \begin{equation}
    \label{eq:finite-sample}
    \prob\{ V(\theta_\nsample) \leq \hat{V}_\nsample \} \geq 1 - \beta, \quad \beta \in (0, 1),\; \nsample \in \N.
  \end{equation}
As mentioned above, \ac{DRO} achieves this by construction.
We construct an \textit{ambiguity set} $\amb: \Xi^\nsample \rightrightarrows \meas(\Xi)$ 
where $\meas(\Xi)$ denotes the set of all distributions over $\Xi$.
Equipped with this ambiguity set, we solve
\begin{equation} \tag{DRO} \label{eq:dro}
  \hat{V}_\nsample = \inf_{\theta \in \Theta} \sup_{P \in \amb(\Xi_\nsample)} \E_P[\ell(\theta, \xi)], \quad \theta_\nsample \in \argmin_{\theta \in \Theta} \sup_{P \in \amb(\Xi_\nsample)} \E_P[\ell(\theta, \xi)].
\end{equation}
It is apparent that for \eqref{eq:finite-sample} to hold it suffices that
$\prob \{ \Ps \in \amb(\Xi_\nsample) \} \geq 1 - \beta$.
Note that this property is theoretically satisfied by most existing \ac{DRO} formulations.
However, the main challenge is to find, among the \ac{DRO} formulations 
that satisfy \eqref{eq:finite-sample}, the ones which yield 
the least conservative solution, resulting in a scheme that does not 
sacrifice excessive practical performance for its theoretical guarantee.

%% file: sections/cadro.tex
We will now describe our extension of the methodology described in 
\cadro{} \citep{schuurmans_DistributionallyRobustOptimization_2023}.
We start by briefly summarizing the underlying motivation.

The central idea behind \cadro{} is to compute some reference solution
$\thref \in \Theta$ and to consider the scalar observations
$\ell(\bar \theta, \xi_k)$, $k \in [\nsample]$
rather than building an ambiguity set based on the sample $(\xi_i)_{i=1}^{\nsample}$.
\cite{schuurmans_DistributionallyRobustOptimization_2023} motivate this 
through a geometric argument based on a finite-dimensional representation of the 
distribution in the discrete setting.
Although this intuition largely carries over to the general setting,
we additionally highlight here some practical benefits to this approach 
over working with observations of $\xi_k$.
In many applications, e.g., in control, the uncertainty $\xi$ may represent
(sequences of) external disturbances 
which may be difficult to measure directly. On the other hand, 
a closed-loop cost (or reward) for a given policy is typically more readily observable,
as we illustrate in \cref{sec:mult}.
Furthermore, as the finite-sample guarantee does not require any assumptions on the 
reference decision $\bar \theta$, the proposed method provides a principled 
way to simultaneously certify \textit{and} robustify arbitrary solution estimates,
potentially inheriting much of their practical performance. This is illustrated
in \cref{sec:comparison}.
We emphasize that these reference solutions may also be data-driven solutions based on an independent 
sample, as proposed in \cite{schuurmans_DistributionallyRobustOptimization_2023}.

\subsection{Ambiguity set}

Fix $\bar \theta \in \Theta$ and define the measurable map
$\barl: \xi \mapsto \ell(\bar\theta, \xi)$.
Correspondingly, 
$v_k \dfn \barl(\xi_k)$ are independent and identically distributed random variables. 
We denote their common \ac{cdf} by
\begin{equation*}
  F(t) \dfn \prob \{ \barl(\xi) \leq t \} = P^\star\{\xi\in\Xi:\barl(\xi)\leq t\},
  \qquad t\in\R.
\end{equation*}

\begin{wrapfigure}[9]{r}{0.38\textwidth}
  \centering
  \includegraphics{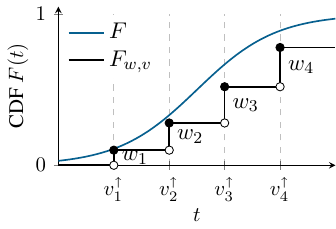}
  \vspace{-16pt}
  \caption{Illustration of $F_{w,v}\leq F$.
  }
  \label{fig:stochatic-dominance-wt-cdf}
\end{wrapfigure}
We say that a random variable $\hat v$ with \ac{cdf} $\hat F$ \textit{stochastically
dominates} the reference loss $\barl(\xi)$ if
$\hat F(t) \leq F(t)$ for all $t \in \R$.
This implies
$\E[\barl(\xi)] \leq \E[\hat v]$
\cite[eq. 1.A.7]{shaked_StochasticOrders_2007} (provided the expectations exist).
Thus, a lower bound on $F$
provides an upper bound on the expected out-of-sample cost
$V(\thref) = \E[\barl(\xi)]$.
Our aim is thus to use the observations $(v_k)_{k=1}^{\nsample}$
to lower bound $F$ with high probability.

To this end, let us define the weighted empirical \ac{cdf} of a vector $v \in \R^\nsample$ 
of observations as
\begin{equation*}
  F_{w,v}(t) \dfn \sum_{i=1}^{\nsample}
  w_i \1_{(-\infty,t]}(\srt{v}_i), \qquad t \in \R,
\end{equation*}
where $w \in \simplex_\nsample$ is an arbitrary weight vector.
As illustrated in \cref{fig:stochatic-dominance-wt-cdf},
since $F_{w,v}$ is piecewise constant and any \ac{cdf} $F$ is nondecreasing,
it suffices that $F_{w,v}(\srt{v}_i) \leq F(\srt{v}_i)$ for all $i \in [\nsample]$.
In fact, we have
\(
  F \geq F_{w,v} \iff F(\srt{v}_i) \geq \sum_{j=1}^{i} w_{j}, 
\)
for all \(i \in [\nsample]\).
Defining for a given reference $\barl: \Xi \to \R$, the ambiguity 
set $\amb_{\barl}$
as the set of all distributions for which the \ac{cdf} of 
$\barl$ is lower bounded by $F_{w,v}$, we have
\begin{equation}\label{eq:ambiguity}
  \amb_{\barl}(v,w) = \Big\{ P \in \meas(\Xi) \mid P\{\barl(\xi) \leq \srt{v}_i\} \geq \sum_{j=1}^i w_j, \; i \in [\nsample] \Big\}.
\end{equation}
Thus, it remains to select $w \in \simplex_{\nsample}$
so that for a given $\beta \in (0, 1)$, the following coverage condition holds:
\begin{equation} \label{eq:ambiguity-coverage}
  \prob\{ \Ps \in \amb_{\barl}(v,w) \} \geq 1 - \beta.
\end{equation}
As we will see, $w$ will typically be selected independently from the data, leaving 
$v$ as the only random variable in \eqref{eq:ambiguity-coverage}.
Finally, we note that since stochastic dominance implies a bound on the mean, the ambiguity 
set \eqref{eq:ambiguity} is a subset of the corresponding mean-constrained
\cadro{} ambiguity set on the same support
\citep{schuurmans_DistributionallyRobustOptimization_2023}, using identical
reference solutions and cdf bounds.
As a result, the corresponding cost bound $V_\nsample$ will be at most that of the original formulation.

\subsection{Ambiguity set calibration}\label{sec:calibration}

\input{sections/calibration}

%% file: sections/calibration.tex
In what follows,
we will assume that we have access to some $\bar{v} \in \R$ such that
$\barl(\xi) \leq \bar{v}$, \as.
This assumption may be relaxed, for instance by 
assuming that $\E\big[ [\barl(\xi) - \bar{v}]_+ \big] \leq \epsilon$ for some known
$\epsilon \geq 0$.
This extension is straightforward to carry out, but necessitates separate 
treatment in many of the developments below.
In the bounded case, on the other hand, we may simply treat the tail of the 
distribution by appending $\bar{v}$ to $v$, writing $v_{\nsample + 1} = \bar v$.
We therefore opt to focus on this case here.

We now describe several ways to select the weight vector $w \in \simplex_{\nsample + 1}$ 
such that \eqref{eq:ambiguity-coverage} holds.
It will be convenient to define the partial sums 
$q_{i} = \sum_{j=1}^i w_j$, $i \in [\nsample + 1]$. Setting
$q_0 = 0$, we recover the original weights as
$w_{i} = q_{i} - q_{i-1}$, $i \in [\nsample+1]$.
We have the following basic result.

\begin{lemma}
\label{lem:uniform-order-statistic-comparison}
  Let $v_i$, $i \in [\nsample]$, be \ac{iid} random variables with
  common \ac{cdf} $F$,
  and let $U \sim \Unif([0,1]^{\nsample})$.
  For every fixed $0 \leq q_1 \leq \cdots \leq q_{\nsample} \leq 1$,
  \begin{equation}\label{eq:uniform-order-statistic-comparison}
    \prob\bigl(q_i \leq F(\srt{v}_i),\ \forall i \in [\nsample]\bigr)
    \geq
    \prob\bigl(q_i \leq \srt{U}_i,\ \forall i \in [\nsample]\bigr).
  \end{equation}
  This holds with equality if $F$ is continuous.
\end{lemma}

\begin{proof}
  Let $F^{-1}(u) \dfn \inf\{z \in \R \mid F(z) \geq u\}$,
  $u \in (0,1)$, denote the generalized inverse of $F$.
  By the inverse-transform construction
  \cite[Thm. 1.2.2]{durrett2019probability},
  the \ac{iid} random variables $Y_i = F^{-1}(U_i)$, $i \in [\nsample]$,
  have common distribution function $F$.
  Thus $Y = (Y_i)_{i=1}^{\nsample}
  \eqd (v_i)_{i=1}^{\nsample}$.
  Since $F^{-1}$ is nondecreasing and
  $F(F^{-1}(u)) \geq u$ for every $u \in (0,1)$,
  \(
    F(\srt{Y}_i) = F(F^{-1}(\srt{U}_i)) \geq \srt{U}_i
  \), $i \in [\nsample]$,
  almost surely.
  Hence, whenever $q_i \leq \srt{U}_i$ for all $i \in [\nsample]$,
  we also have $q_i \leq F(\srt{Y}_i)$ for all $i \in [\nsample]$.
  Taking probabilities and using equality in distribution proves
  the claimed inequality.
  If $F$ is continuous, $F(F^{-1}(u)) = u$ for every $u \in (0,1)$,
  so the probabilities coincide.
\end{proof}

As a straightforward consequence of \cref{lem:uniform-order-statistic-comparison},
any fixed $w \in \simplex_{\nsample + 1}$ for which the right-hand side of
\eqref{eq:uniform-order-statistic-comparison} is at least $1 - \beta$
satisfies \eqref{eq:ambiguity-coverage}.
Based on this result, \cite{coppens2023ordered} proposed several methods 
that optimize the weights $w$ (or equivalently, $q$) subject to this constraint,
aiming to obtain the tightest possible lower bound.

A slightly less sharp (but simpler) result is obtained by 
shifting down the empirical \ac{cdf} by some constant $\gamma$, i.e.,
setting $q_i = [\frac{i}{N} - \gamma]_+$, $i \in [\nsample]$, while 
maintaining $q_{\nsample + 1} = 1$.
To select $\gamma$, consider the one-sided uniform \ac{KS} statistic \citep{smirnov1948table}
\(
  D_\nsample^+ \dfn
  \max_{i \in [\nsample]}\{i/\nsample - \srt{U}_i\}.
\)

\begin{proposition}
  \label{prop:calibration-ks}
  Let $\gamma \in [0,1]$ and set $q_0 = 0$,
    \(q_i = [\tfrac{i}{\nsample} - \gamma]_+\), \(i \in [\nsample]\),
    \(q_{\nsample + 1} = 1\),
    \(w_i = q_i - q_{i-1}\).
  If 
  $\prob\{D_\nsample^+ \leq \gamma\} \geq 1 - \beta$, 
  then \eqref{eq:ambiguity-coverage} holds.
  In particular, this holds for
  \begin{equation}\label{eq:dkw}
    \gamma = \min\big\{1,
      \sqrt{\tfrac{\log(1/\beta)}{2\nsample}}
    \big\}.
    \end{equation}
\end{proposition}

\begin{proof}
  For the given choices of $q_i$,
  the event in the right-hand side of \eqref{eq:uniform-order-statistic-comparison}
  is equivalent to $\{D_\nsample^+ \leq \gamma\}$.
  The first claim thus follows from
  \cref{lem:uniform-order-statistic-comparison}.
  The one-sided \ac{DKW} bound gives
  $\prob\{D_\nsample^+ > \gamma\} \leq \exp(-2\nsample\gamma^2)$
  \citep{massart_TightConstantDvoretzky_1990}. This proves the second claim for
  $\frac{\log(1/\beta)}{2\nsample} < 1$, whereas for $\gamma = 1$, it holds trivially.
\end{proof}

\Cref{prop:calibration-ks} provides two direct ways to calibrate $\gamma$:
either
\begin{inlinelist}[or]
  \item by setting $\gamma$ equal to the $(1 - \beta)$-quantile of
  $D_\nsample^+$, which can be computed numerically
  \item by evaluating \eqref{eq:dkw}.
\end{inlinelist}
Note that the latter is slightly more conservative, so the former 
is typically preferable, except under very strict computational constraints.

\begin{remark}
  Suppose that $\thref$ (and thus $\barl = \ell(\thref, \cdot)$) is determined based on an independent dataset
  and is therefore a random variable. Then, 
  conditional on $\thref$, 
  the calibration observations remain \ac{iid} with common distribution $\Ps$.
  Hence,
  \[
    \prob\{ \Ps \in \amb_{\barl}(v, w) \mid \thref \} \geq 1 - \beta, \as.
  \]
  Thus, by the tower property, $\prob \{ \Ps \in \amb_{\barl}(v, w) \} 
  = \E \big[ \prob \{ \Ps \in \amb_{\barl}(v, w) \mid \thref \}\big] \geq 1 - \beta$.
\end{remark}

%% file: sections/tractable.tex
Given a calibrated ambiguity set $\amb$ of the form \eqref{eq:ambiguity},
we now shift our attention to solving the corresponding \ac{DRO} problem 
\eqref{eq:dro}.
Without loss of generality, we assume $w_i > 0$ for every $i$.
Indeed, any threshold $\srt{v}_i$ with $w_i = 0$, may simply be discarded without
changing the weighted \ac{cdf}.

\begin{figure}[htb!]
  \centering
  \includegraphics{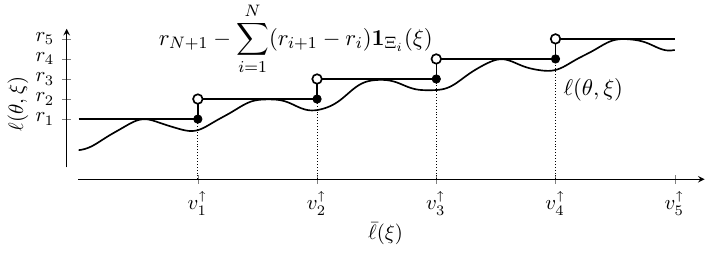}
  \caption{Illustration of the upper bound constructed in the proof of
    \cref{prop:sublevel-reformulation}.}
  \label{fig:illustration-cdf-amb-bound}
\end{figure}

\begin{proposition}
    \label{prop:sublevel-reformulation}
    Fix $w\in\simplex_{\nsample+1}$, $v \in \R^{\nsample+1}$ and
    $\theta, \thref \in \Theta$, and let $\amb = \amb_{\barl}(v, w)$, as defined in \eqref{eq:ambiguity}.
    Assume that the sublevel sets
    $\Xi_i \dfn \{\xi \in \Xi:\barl(\xi) \leq \srt{v}_i\}$ are nonempty.
    Then,
    \[
        \sup_{P\in\amb}\E_P[\ell(\theta,\xi)]
        =
        \sum_{i=1}^{\nsample+1} w_i \sup_{\xi \in \Xi_i} \ell(\theta, \xi).
    \]
\end{proposition}
\begin{proof}
    If $\ell(\theta,\cdot)$ is unbounded above on some $\Xi_i$,
    both sides equal $+\infty$.
    Indeed, the distributions
    $P = \sum_{j=1}^{\nsample+1} w_j\delta_{\zeta_j}$,
    with $\zeta_j \in \Xi_j$,
    satisfy $P(\Xi_k) \geq \sum_{j=1}^k w_j$ for every
    $k \in [\nsample+1]$,
    since $\zeta_j \in \Xi_j \subseteq \Xi_k$ whenever $j \leq k$.
    Their expected loss can be made arbitrarily large by varying
    $\zeta_i$ while keeping the other points fixed, since $w_i > 0$.
    Otherwise,
    write
    \(
        r_i \dfn
        \sup_{\xi \in \Xi_i}
        \ell(\theta,\xi),
    \) 
    \(i \in [\nsample+1]\).
    These are finite and since the sets $\Xi_i$ are nested, they satisfy $r_1\le\cdots\le r_{\nsample+1}$.
    For every $\xi\in\Xi_{\nsample+1}$,
    \begin{equation}\label{eq:cost-ineq}
        \ell(\theta,\xi)
        \le
        r_{\nsample+1}
        -
        \sum_{i=1}^{\nsample}(r_{i+1}-r_i)
        \1_{\Xi_i}(\xi),
    \end{equation}
    as illustrated in \cref{fig:illustration-cdf-amb-bound}.
    Indeed, if $k = \min \{ k: \xi \in \Xi_k \}$, then, 
    $\1_{\Xi_i}(\xi) = 0$ for all $i < k$, and 1 otherwise.
    Thus, the right-hand side becomes
    \(
        r_{\nsample+1}
        -
        \sum_{i=k}^{\nsample}(r_{i+1}-r_i) = r_k.
    \)

    Every $P\in\amb$ satisfies
    $P\{\barl(\xi)\le\srt{v}_{\nsample+1}\}=1$.
    Taking expectations in \eqref{eq:cost-ineq} and using \eqref{eq:ambiguity}
    gives, for all $P \in \amb$,
    \[
        \begin{aligned}
        \E_P[\ell(\theta,\xi)]
            \leq
            r_{\nsample+1}
            -
            \sum_{i=1}^{\nsample}(r_{i+1}-r_i)
            P\{\xi \in \Xi_i\}
            \leq
            r_{\nsample+1}
            -
            \sum_{i=1}^{\nsample}(r_{i+1}-r_i)
            \sum_{j=1}^{i}w_j =\sum_{i=1}^{\nsample+1}w_i r_i.
        \end{aligned}
    \]

    Conversely, for any $\zeta_i \in \Xi_i$, $i \in [\nsample+1]$,
    the measure $P_\zeta = \sum_{i=1}^{\nsample+1}w_i\delta_{\zeta_i}$ belongs to $\amb$,
    since $P_\zeta(\Xi_k) \geq \sum_{i=1}^k w_i$. Therefore,
    \(
            \sup_{P\in\amb}\E_P[\ell(\theta,\xi)]
            \ge
            \sup_{
              \zeta_i \in \Xi_i
            }
            \sum_{i=1}^{\nsample+1}w_i\ell(\theta,\zeta_i)
            =
            \sum_{i=1}^{\nsample+1}w_i
            \sup_{\xi \in \Xi_i}
            \ell(\theta,\xi).
    \)
The equality follows by separability and nonnegativity of $w_i$.
\end{proof}

\Cref{prop:sublevel-reformulation} reduces the distributional problem
to finitely many worst-case problems over the sub-level sets of $\barl$.
In many cases of practical interest, these problems can be reformulated 
exactly using duality \citep{ben-talRobustOptimization2009}, \citep[\S 7]{kuhn_DistributionallyRobustOptimization_2025}.
We give two particular cases which are 
useful for the experiments in \cref{sec:numerical}.

\begin{corollary}[Max-of-affine costs]
  \label{cor:affine-reformulation}
  Suppose that
  \begin{equation*}
    \Xi = \{\xi \in \R^d:C\xi \leq h\}, \qquad
    \ell(\theta,\xi) = \max_{k \in [K]}
    \{a_k(\theta)^\top\xi + b_k(\theta)\},
  \end{equation*}
  where $C \in \R^{m\times d}$, $h \in \R^m$,
  and $\barl(\xi) = \ell(\thref,\xi)$.
  Let $\bar{A} \in \R^{K\times d}$ have rows
  $a_k(\thref)^\top$ and let
  $\bar{b} \dfn (b_k(\thref))_{k=1}^K$.
  Assume that every $\Xi_i$ is nonempty.
  Then the optimal value of the \ac{DRO} problem equals
  \begin{equation*}
    \begin{aligned}
      \inf_{\theta \in \Theta,s,\lambda \geq 0,\mu \geq 0}\quad
      & \sum_{i=1}^{\nsample+1} w_i s_i \\
      \st\quad
      & C^\top\lambda_{ik}
        + \bar{A}^\top\mu_{ik} = a_k(\theta),
      & i \in [\nsample+1],\ k \in [K].
        \\
      & h^\top\lambda_{ik}
        + (\srt{v}_i\mathbf{1} - \bar{b})^\top\mu_{ik}
        + b_k(\theta) \leq s_i,
      & i \in [\nsample+1],\ k \in [K].
    \end{aligned}
  \end{equation*}
\end{corollary}

\begin{proof}
  The sets $\Xi_i$ in \cref{prop:sublevel-reformulation} are the polyhedra
  \(
    \Xi_i = \{\xi:C\xi \leq h,\
      \bar{A}\xi \leq \srt{v}_i\mathbf{1} - \bar{b}\}.
  \)
  Linear programming duality gives
  \begin{equation*}
    \begin{aligned}
      \sup_{\xi \in \Xi_i}
      \{a_k(\theta)^\top\xi + b_k(\theta)\}
      = \inf_{\lambda,\mu\geq0}\quad
      & h^\top\lambda
        + (\srt{v}_i\mathbf{1} - \bar{b})^\top\mu
        + b_k(\theta)
      \st\quad
      & C^\top\lambda + \bar{A}^\top\mu = a_k(\theta).
    \end{aligned}
  \end{equation*}
  Introducing epigraph variables $s_i$
  and applying \cref{prop:sublevel-reformulation} proves the claim.
\end{proof}

\begin{corollary}[Quadratic costs]
  \label{cor:quadratic-reformulation}
  Suppose that $\Xi = \R^d$ and
  \begin{equation*}
    \ell(\theta,\xi) = \|D(\theta)\xi + d(\theta)\|_2^2,
    \qquad \barl(\xi) = \ell(\thref,\xi),
  \end{equation*}
  where $D(\theta) \in \R^{p\times d}$ and
  $d(\theta) \in \R^p$.
  Define $R \dfn D(\thref)^\top D(\thref)$,
  $r \dfn D(\thref)^\top d(\thref)$, and
  $c \dfn \|d(\thref)\|_2^2$.
  Assume that $R \succ 0$ and
  $\srt{v}_i > c - r^\top R^{-1}r$ for every $i \in [\nsample+1]$.
  Then the optimal value of the \ac{DRO} problem equals
  \begin{equation}\label{eq:quadratic-cadro-reformulation}
    \begin{aligned}
      \inf_{\theta \in \Theta, \lambda \geq 0, s}\quad
      & \sum_{i=1}^{\nsample+1} w_i s_i 
      \quad \st\quad
      & \begin{bmatrix}
          \lambda_i R & \lambda_i r & D(\theta)^\top \\
          \lambda_i r^\top & s_i + \lambda_i(c - \srt{v}_i)
            & d(\theta)^\top \\
          D(\theta) & d(\theta) & I_p
        \end{bmatrix} \succeq 0,
        \qquad i \in [\nsample+1].
    \end{aligned}
  \end{equation}
  If $\Theta$ is convex and $D,d$ are affine in $\theta$,
  this is a convex problem.
  In particular, it is a semidefinite program, provided that 
  $\Theta$ admits a semidefinite representation.
\end{corollary}

\begin{proof}
  In this setting, $\Xi_i$ from \cref{prop:sublevel-reformulation} 
  are the compact ellipsoids
  \(
    \Xi_i = \{\xi:\xi^\top R\xi + 2r^\top\xi + c \leq \srt{v}_i\}.
  \)
  The condition on $\srt{v}_i$ ensures strict feasibility.
  By the S-lemma, $\ell(\theta,\xi) \leq s_i$ for all
  $\xi \in \Xi_i$ if and only if there exists $\lambda_i \geq 0$
  such that
  \begin{equation*}
    s_i - \|D(\theta)\xi + d(\theta)\|_2^2
    + \lambda_i(\xi^\top R\xi + 2r^\top\xi + c - \srt{v}_i)
    \geq 0, \qquad \forall\xi \in \R^d.
  \end{equation*}
  Expressing this as a positive-semidefinite
  matrix and taking a Schur complement yields
  \eqref{eq:quadratic-cadro-reformulation}.
\end{proof}

When an exact reformulation is unavailable,
the constraints $s_i \geq \sup_{\xi\in\Xi_i}\ell(\theta,\xi)$
define a semi-infinite program. Such problems can be approached using discretization,
exchange, or local-reduction methods \citep{hettich1993semi}.

%% file: sections/experiments/ex-mult-noise.tex
\subsection{Stabilization under Multiplicative Noise}
\label{sec:mult}
\begin{wrapfigure}[11]{r}{0.28\textwidth}
  \vspace{-18pt}
  \centering
  \includegraphics{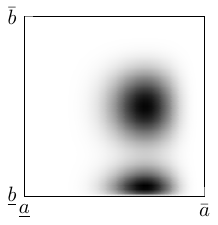}
  \vspace{-10pt}
  \caption{Probability density of $(a_k, b_k)$.}
  \label{fig:mult-noise-density}
\end{wrapfigure}
To illustrate the practical utility of \cadro, we consider the following 
standard control example.
We consider the scalar dynamical system
\(
  x_{k+1} = a_k x_k + b_k u_k,
\)
where $\xi_k = (a_k, b_k) \in \Xi = [\underline a, \bar a] \times [\underline b, \bar b]$, $k \in \N$
are \ac{iid} random variables, whose distribution is unknown to the controller.
The joint density of $(a_k, b_k)$ is plotted in \cref{fig:mult-noise-density}.

Our goal is to design (and certify) a mean-square stabilizing control law $\kappa: x \mapsto K x$ for this system.
Under this control law, independence of $\xi_k$ and $x_k$ yields
\( 
  \E[ x_{k+1}^2 ] = \E[ (a_k + b_k K)^2 ] \E [ x_k^2 ].
\)
Therefore, the closed-loop system is mean-square stable if and only if 
\[ 
  \E [ (a_k + b_k K)^2 ] < 1. 
\]
As the distribution of $a_k$ and $b_k$ is unknown and this condition cannot be exactly evaluated,
one may attempt to instead stabilize the system robustly. For this example, however,
it can be verified numerically that
\( 
  \inf_{K \in \R} \max_{(a_k, b_k) \in \Xi}(a_k + b_k K)^2 > 1,
\)
and thus, no robustly stabilizing controller exists.

Moreover, direct measurements of $\xi_k$ are typically not available. 
Indeed, assuming we can measure the states $x_k$ during some rollout 
under a candidate feedback gain $\bar{K}$, we may obtain observations 
\(\frac{x_{k+1}}{x_k} = a_k + b_k \bar{K}\).
However, as this yields only one scalar 
observation for two unknown values, estimating the distribution of 
$\xi_k$ itself is not straightforward \citep{coppens_ProvablyStableLearning_2024,xing_LinearSystemIdentification_2020}.
Fortunately, \cadro{} requires only a scalar estimate of the cost. Setting 
$\ell(K, \xi) = (a + b K)^2$ we take
$\barl(\xi) = \ell(\bar{K}, \xi)$, where $\bar{K} \in \R$ is an arbitrary feedback gain.

\begin{figure}[htb]
  \centering
  \begin{minipage}[t]{0.48\textwidth}
    \centering
    \includegraphics{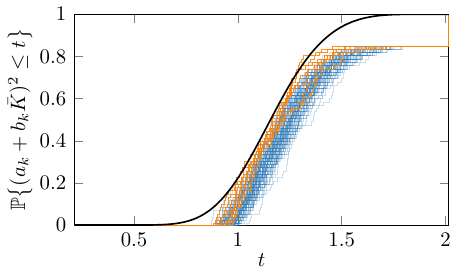}
  \end{minipage}\hfill
  \begin{minipage}[t]{0.48\textwidth}
    \centering
    \includegraphics{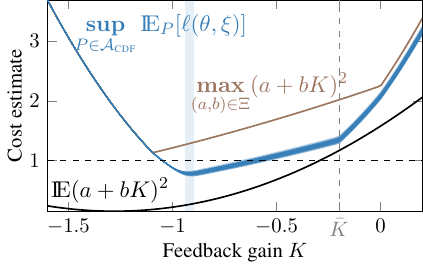}
  \end{minipage}
    \caption{
      \textit{(Left)} 
      \Ac{cdf} of the reference cost $(a_k + b_k \bar{K})^2$
      and 100 data-driven lower bounds, each based on $\nsample=64$ randomly sampled data points.
      In this experiment, 5/100 (highlighted in \textcolor{violationcolor}{orange}) bounds were not uniform lower bounds on the
      true-but-unknown \ac{cdf}.
      \textit{(Right)}
      Resulting cost upper bounds as a function of the feedback gain $K$.
      For all realizations, the computed gain $K$ belongs to the interval indicated 
      in blue.
    }
    \label{fig:mult-noise-cdf}
\end{figure}

In this example, we collect 64 data points by means of 8 rollouts of 8 time steps each 
(depending on the specific setup and stability of the system, shorter or longer 
rollouts are equally valid), using $\bar{K} = -0.2$. Note that this gain 
is in fact not stabilizing.
Using the exact one-sided Kolmogorov--Smirnov calibration in
\cref{prop:calibration-ks}, we construct a lower bound on the \ac{cdf} of
$\barl(\xi)$ with failure probability $\beta = 0.05$.
The left panel in \cref{fig:mult-noise-cdf} 
shows the thusly obtained \ac{cdf} bounds over 100 independent training samples.
In this case, we find that the data-driven estimate uniformly bounds 
the true \ac{cdf} in exactly 95 / 100 cases, indicating that the 
estimates are well-calibrated.
The corresponding \cadro{} cost surrogates $\sup_{P \in \ambcdf} \E_{P}[\ell(K, \xi)]$
are shown in \cref{fig:mult-noise-cdf} (right).
Out of the 100 realizations, all resulted in a mean-square stabilizing gain.

\begin{figure}[htb!]
  \centering
  \begin{minipage}[t]{0.32\textwidth}
    \centering
    \includegraphics{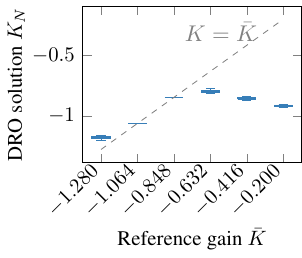}
  \end{minipage}\hfill
  \begin{minipage}[t]{0.32\textwidth}
    \centering
    \includegraphics{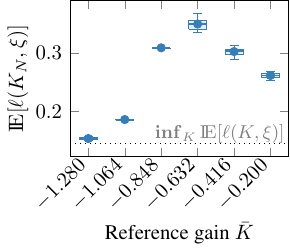}
  \end{minipage}\hfill
  \begin{minipage}[t]{0.32\textwidth}
    \centering
    \includegraphics{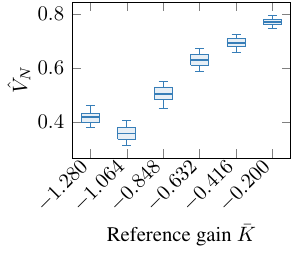}
  \end{minipage}
  \caption{The effect of the reference solution on the quality of and conservatism of \cadro.
    (\textit{Left}) Reference solution versus \cadro{} solution;
    (\textit{Center}) True expected out-of-sample cost;
    (\textit{Right}) Predicted cost upper bound.
  }
  \label{fig:effect-of-initial}
\end{figure}

In \cref{fig:effect-of-initial}, 
we study the effect of the reference solution $\bar K$. 
The optimal gain (under the true distribution) is approximately $K^\star = -1.28$, achieving 
$\E[\ell(K^\star, \xi)] = 0.146$.
It can be observed that in this example, a poor (destabilizing) reference 
gain gets significantly corrected by $\cadro{}$, whereas reference solutions 
that already perform relatively well typically get maintained.
Indeed, for these small sample sizes, and for sufficiently good initial solutions, 
it is expected that there will not be sufficient evidence in the data to conclude 
that a better solution exists under the worst-case distribution.
This threshold typically becomes lower as the sample size increases.

%% file: sections/experiments/comparison.tex
\subsection{Comparison with existing methods}\label{sec:comparison}

Next, we compare the out-of-sample cost and the provided upper bound 
$V_N$ for different methods. In particular, we compare against $p$-Wasserstein 
\ac{DRO} \citep{kuhn_WassersteinDistributionallyRobust_2019}, with $p \in \{1, 2\}$, 
for two different examples.
We write $W_p$ \texttt{(valid)} when it uses a statistically valid radius,
i.e., one that ensures \cref{eq:ambiguity-coverage}.
For these, the radii for the Wasserstein examples are based on \cite{fournierRateConvergenceWasserstein2015}.
In addition, we compare with $W_p$ \texttt{(CV)}, where the radius 
is calibrated heuristically using 5-fold cross-validation.
For \cadro{}, the available data is split into two sets. The first
is used to compute a reference solution, whereas the second is used to calibrate
the ambiguity set and solve the \ac{DRO} problem.
E.g., \cadro{} \texttt{(SAA)} uses \ac{SAA} to compute its reference solution.
For simplicity, we use a 50-50 split between the datasets, although 
better choices are typically possible \citep{schuurmans_DistributionallyRobustOptimization_2023}.

In addition, we compare against a naive sample average approximation, where the 
same data split is used, and the second half of the dataset is used to compute a
mean bound on the cost using the same \ac{cdf} bound as \cadro{}.
We refer to this method as \texttt{safe-SAA} in the figures.

\input{sections/experiments/portfolio.tex}
\input{sections/experiments/affine-dist-fb.tex}

\paragraph{Results}
The results are given in \cref{fig:portfolio,fig:adf-results}.
In both examples, the concentration-calibrated Wasserstein methods yield
conservative cost bounds over the sample sizes considered.
Nevertheless, in the affine disturbance-feedback example, the resulting
decisions achieve low out-of-sample costs.
Using these decisions as references, \cadro{} achieves similar out-of-sample
performance while providing substantially tighter cost bounds.

However, for the portfolio optimization problem, using Wasserstein \ac{DRO}
(with a cross-validated radius) as a reference does not allow \cadro{} to inherit its
excellent out-of-sample cost. We conjecture this is due to the piecewise linear 
structure of the problem, which may cause \cadro{} to stay at the same vertex until
enough data is collected, and the optimal vertex switches.

Finally, we observe that as expected, the performance of \ac{SAA} exhibits rather 
high variance, and although it provides relatively good solutions at moderate sample 
sizes for portfolio optimization, it provides significantly worse cost bounds, 
whereas \cadro{} is able to provide the lowest valid cost bounds 
in both examples.

%% file: sections/experiments/portfolio.tex
\paragraph{Mean-CVaR Portfolio optimization}

We adapt the portfolio optimization problem from \cite{mohajerin-esfahani-kuhn-2018}.
Let $\xi \in \R^d$ denote the vector of asset returns and let
$w \in \Delta_d \dfn \{w \in \R_+^d : \mathbf{1}^\top w = 1\}$
denote the portfolio weights.
We minimize the expected negative return plus a \ac{cvar}
penalty on the portfolio loss $-w^\top\xi$.
For a risk weight $\rho > 0$ and tail probability
$\alpha_{\mathrm{cvar}} \in (0,1)$, we aim to solve
\(
  \min_{w \in \Delta_d,\;\tau \in \R}
  \E\big[-w^\top\xi + \rho\big(
    \tau + \frac{[-w^\top\xi - \tau]_+}{\alpha_{\mathrm{cvar}}}
  \big)\big].
\)
Thus, with $\theta = (w,\tau)$,
the loss is piecewise affine.
We use $d = 10$ assets, $\rho = 0.5$, and
$\alpha_{\mathrm{cvar}} = 0.2$.
The returns are independent normal random variables with mean $0.08$
and standard deviation $0.15$, conditioned to lie in $\Xi = [-0.3,0.5]^{10}$.

\begingroup
\begin{figure}[htb!]
  \centering
  \begin{minipage}[t]{0.48\textwidth}
    \includegraphics{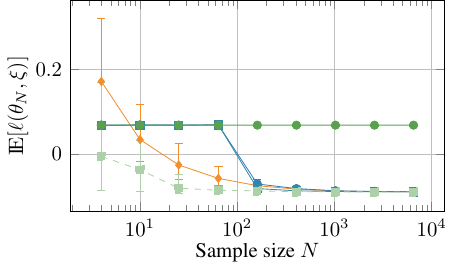}
  \end{minipage}\hfill
  \begin{minipage}[t]{0.48\textwidth}
    \includegraphics{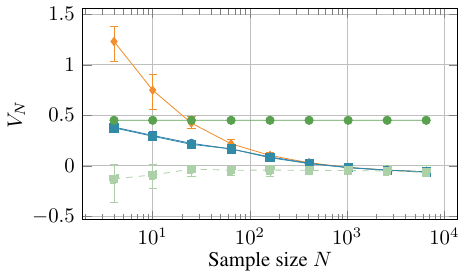}
  \end{minipage}
  \par\vspace{-14pt}
  \makebox[\textwidth][c]{%
    \adjustbox{max width=\textwidth}{%
      \includegraphics{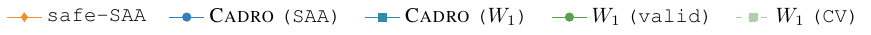}%
    }%
  }
  \caption{
    Out-of-sample performance and cost upper bounds for the Mean-CVaR portfolio optimization problem.
    Dashed lines indicate that the method does not provide out-of-sample guarantees.
  }
  \label{fig:portfolio}
\end{figure}
\endgroup

%% file: sections/experiments/affine-dist-fb.tex
\paragraph{Affine disturbance feedback}

We consider a simple second-order dynamical system $x_{t+1} = Ax_t + B(u_t + w_t)$,
where $A$, $B$ are the zero-order-hold discretizations of 
$A_c = \left[\begin{smallmatrix}
  0 & 1 \\ -k / m & - c / m
\end{smallmatrix}\right]$ and 
$B_c = \left[ \begin{smallmatrix}
  0 & 1/m
\end{smallmatrix}\right]^\top$, respectively, with sampling interval $h$.
Given a horizon $H \in \N$, the uncertainty is the full disturbance trajectory
$\xi = (w_0,\ldots,w_{H-1}) \in \R^H$.
Our goal is to design a strictly causal affine disturbance-feedback policy
\(
  u_t = a_t + \sum_{j=0}^{t-1}L_{tj}w_j,
\)
$t = 0,\ldots,H-1$, or 
equivalently, $U = a + L\xi$,
where $U = (u_0,\ldots,u_{H-1})$ and $L$ is strictly lower triangular.
The decision variable is $\theta = (a, L)$.
We minimize the standard quadratic control cost 
\( \sum_{t=0}^{H-1} \left(x_{t+1}^\top Qx_{t+1} + r u_t^2\right)
\)
from a fixed initial state $x_0$.
We impose $-b \leq a_t \leq b$ and $-b \leq L_{tj} \leq b$
for all offsets and free entries of $L$.
Stacking the weighted states and inputs yields
$\ell(\theta,\xi) = \|D(\theta)\xi + d(\theta)\|_2^2$,
where $D$ and $d$ are affine in $\theta$. Thus \cref{cor:quadratic-reformulation} 
applies.
Disturbance trajectories are sampled uniformly from the unit Euclidean ball.

\begingroup
\begin{figure}[htb!]
  \centering
  \begin{minipage}[t]{0.48\textwidth}
    \includegraphics{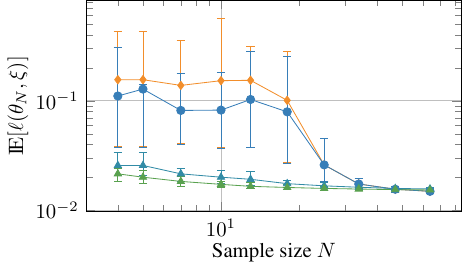}
  \end{minipage}\hfill
  \begin{minipage}[t]{0.48\textwidth}
    \includegraphics{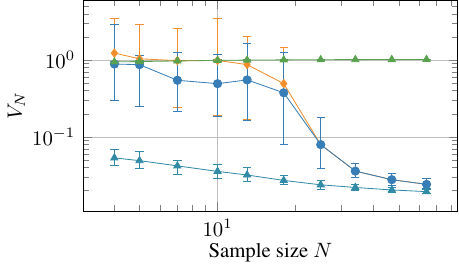}
  \end{minipage}
  \makebox[\textwidth][c]{%
    \adjustbox{max width=\textwidth}{%
      \includegraphics{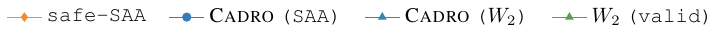}%
    }%
  }
  \caption{
    Out-of-sample performance and cost upper bounds for the affine disturbance feedback example. 
}
  \label{fig:adf-results}
\end{figure}
\endgroup

%% file: sections/conclusion.tex
We extended the cost-aware distributionally robust method from \cite{schuurmans_DistributionallyRobustOptimization_2023}
to general, non-discrete distributions, and proposed a new ambiguity set 
which takes into account the full \ac{cdf} of a reference cost 
rather than just its mean. 
We presented a tractable reformulation of the problem and demonstrated its 
behavior on several numerical case studies.

We identify several directions for future work, most notably
proving asymptotic consistency and deriving an upper bound on conservatism.
In addition, we plan to investigate several
extensions, e.g., utilizing multiple reference points
and combining the resulting ambiguity sets using a union bound.
Finally, we plan to test the method on more realistic, nonconvex scenarios.